\documentclass[reqno,11pt]{amsart}

\usepackage{bm}
\usepackage{amssymb,amsfonts,amsmath}
\usepackage{xcolor}
\usepackage{needspace}
\usepackage[numbers,sort&compress]{natbib}
\usepackage[unicode,breaklinks=true,colorlinks=true]{hyperref}
\hypersetup{
  citecolor=[HTML]{006666},
  linkcolor=[HTML]{8B0000},
  urlcolor=[HTML]{800000}
}

\newtheorem{thm}{Theorem}[section]
\newtheorem{lemma}[thm]{Lemma}
\newtheorem{prop}[thm]{Proposition}
\theoremstyle{remark}
\newtheorem{rem}[thm]{Remark}
\numberwithin{equation}{section}
\allowdisplaybreaks[4]

\newcommand{\mR}{\mathbb R}
\newcommand{\dx}{\,\mathrm{d}x}
\newcommand{\dr}{\,\mathrm{d}r}
\newcommand{\dz}{\,\mathrm{d}z}
\newcommand{\dmu}{\,\mathrm{d}\mu}
\renewcommand{\leq}{\leqslant}
\renewcommand{\geq}{\geqslant}

\title[A Liouville theorem in an unbounded cone]{A Liouville theorem for
stationary axisymmetric Navier--Stokes flows in an unbounded cone
with the total Navier-slip boundary condition}
\author[Z. Wu]{Zhipeng Wu}
\address[Z. Wu]{School of Mathematics and Statistics,
Nanjing University of Information Science and Technology,
Nanjing 210044, China}
\email{wuzhipeng@nuist.edu.cn}
\date{}

\begin{document}
\begin{abstract}
	We consider the stationary Navier--Stokes equations with the total
	Navier-slip boundary condition in an unbounded cone
	\(D_\alpha=\{x\in\mathbb R^3:|z|<r\tan\alpha\}\), where
	\(r=\sqrt{x_1^2+x_2^2}\) and \(0<\alpha<\pi/2\).
	We show that any classical axisymmetric solution, smooth up to the boundary away from the vertex, with finite
	Dirichlet integral must be trivial provided that the radial
	velocity satisfies \(u_r\geq-9\nu r/(4|x|^2)\), where \(\nu\)
	denotes the kinematic viscosity.
	For axisymmetric solutions without swirl, i.e., \(u_\theta\equiv0\),
	the above condition on \(u_r\) can be removed.
	In both cases, neither boundedness near the vertex nor any
	additional decay condition at infinity is required.
\end{abstract}
\maketitle

\setcounter{tocdepth}{2}
\tableofcontents

\section{Introduction}

Let \(x=(x_1,x_2,z)\in\mR^3\), \(r=\sqrt{x_1^2+x_2^2}\) and
\(\rho=|x|=\sqrt{r^2+z^2}\). For \(0<\alpha<\pi/2\), we consider the stationary
Navier--Stokes equations
\begin{equation}\label{eq:NS}
 \begin{cases}
  -\nu\Delta_x\bm u+(\bm u\cdot\nabla_x)\bm u+\nabla_x p=0,\\
  \nabla_x\cdot\bm u=0,
 \end{cases}
 \qquad \text{in } D_\alpha,
\end{equation}
where \(D_\alpha\) is the unbounded cone given by
\[
 D_\alpha=\{x\in\mR^3: |z|<r\tan\alpha\}.
\]
Here \(\bm u\) and \(p\) denote the velocity and the pressure,
respectively, and \(\nu>0\) is the kinematic viscosity. On the boundary
of \(D_\alpha\), we impose the total Navier-slip boundary condition
\begin{equation}\label{eq:slip}
 \bm u\cdot\bm n=0,\qquad
 (\mathbb S\bm u\,\bm n)_{\tan}=0
 \qquad\text{on }\partial D_\alpha\setminus\{0\},
\end{equation}
where \(\bm n\) is the unit outer normal and
\[
 \mathbb S\bm u=\tfrac12\bigl(\nabla_x\bm u+(\nabla_x\bm u)^{\mathsf T}\bigr),
 \qquad
 \bm v_{\tan}=\bm v-(\bm v\cdot\bm n)\bm n,\quad \bm v\in\mR^3.
\]

In cylindrical coordinates \((r,\theta,z)\), an axisymmetric solution
of \eqref{eq:NS}--\eqref{eq:slip} takes the form
\[
 \bm u=u_r(r,z)\bm e_r+u_\theta(r,z)\bm e_\theta+u_z(r,z)\bm e_z,
 \qquad p=p(r,z),
\]
where \(\bm e_r\), \(\bm e_\theta\) and \(\bm e_z\) denote the unit vectors
in the radial, azimuthal and axial directions, respectively. We write
the corresponding vorticity as
\[
 \bm\omega:=\nabla_x\times\bm u
 =\omega_r\bm e_r+\omega_\theta\bm e_\theta+\omega_z\bm e_z.
\]
By axisymmetry, one has
\[
 \omega_r=-\partial_z u_\theta,\qquad
 \omega_\theta=\partial_z u_r-\partial_r u_z,\qquad
 \omega_z=\frac{1}{r}\partial_r(ru_\theta).
\]

We remark that the total Navier-slip boundary condition admits
rigid rotations. Indeed, a direct calculation shows that
\[
\bm u=r\bm e_\theta,\qquad p=\frac12 r^2
\]
solves \eqref{eq:NS} and satisfies \eqref{eq:slip} since
\(\bm u\cdot\bm n=0\) and \(\mathbb S\bm u=0\). For this flow,
one has
\[
\bm\omega=2\bm e_z,\qquad
\int_{D_\alpha}|\nabla_x\bm u|^2\dx
=2\int_{D_\alpha}\dx=\infty.
\]

\subsection{Main result}
It is thus natural to ask whether any axisymmetric solution of
\eqref{eq:NS}--\eqref{eq:slip} with finite Dirichlet integral
must be trivial. The following theorem gives an affirmative answer
under a one-sided condition on the radial velocity.

\begin{thm}\label{thm:main}
Let \((\bm u,p)\) be a classical axisymmetric solution of
\eqref{eq:NS}--\eqref{eq:slip}, smooth up to the boundary away from the
vertex. Assume that the Dirichlet integral is finite, i.e.,
\begin{equation}\label{eq:energy}
 \int_{D_\alpha}|\nabla_x\bm u|^2\dx<\infty.
\end{equation}
If the radial velocity satisfies
\begin{equation}\label{eq:inflow}
 u_r\geq-\frac{9\nu r}{4\rho^2}\qquad\text{in }D_\alpha,
\end{equation}
then \(\bm u\equiv0\) in \(D_\alpha\).
\end{thm}

\begin{rem}
\itshape
In the absence of swirl, condition \eqref{eq:inflow} can be dropped
(see Proposition~\ref{prop:noswirl}). Thus, under the regularity
assumptions of Theorem~\ref{thm:main}, a nontrivial axisymmetric
solution of~\eqref{eq:NS}--\eqref{eq:slip} with finite Dirichlet integral requires both swirl and
sufficiently strong inward radial motion, i.e.,
\[
 u_\theta\not\equiv0
 \qquad\text{and}\qquad
 \sup_{x\in D_\alpha}\left(-\frac{\rho^2u_r(x)}{\nu r}\right)>\frac94.
\]
\end{rem}

\subsection{Related work}
Koch, Nadirashvili, Seregin and
\v{S}ver\'ak~\cite[Theorem~5.2]{KNSS} established a Liouville theorem implying that every bounded stationary
axisymmetric solution of the Navier--Stokes equations in \(\mR^3\)
without swirl is constant. In the finite Dirichlet integral setting, Korobkov, Pileckas, and Russo~\cite{KPR} gave a direct proof of the corresponding Liouville theorem for solutions vanishing at infinity. In the presence of swirl,
Chae and Weng~\cite[Section~2.2]{CW} obtained a Liouville theorem
under a one-sided condition on the radial velocity.

Li, Pan and Yang~\cite{LPY} showed that, in an infinite circular pipe with total Navier slip, every smooth stationary axisymmetric solution in \(W^{1,\infty}\) with zero axial flux is a rigid rotation. In bounded conical domains, Li~et~al.~\cite{LPYZZZ} studied the evolution of axisymmetric flows under the Navier--Hodge--Lions boundary condition. More recently, Li, Yang and Zhang~\cite{LYZ} studied such flows under the total Navier-slip boundary condition.

In this paper, we establish a Liouville theorem for
stationary axisymmetric flows in an unbounded cone with
the total Navier-slip boundary condition. We emphasize that
neither boundedness near the vertex nor any additional decay
assumption at infinity is required. Moreover, the one-sided
condition \eqref{eq:inflow} is invariant under the
Navier--Stokes scaling, with the constant \(9/4\) independent
of the opening angle of the cone.

\subsection{Outline of the proof}
A particular feature of the total Navier-slip boundary condition
is that \(u_\theta\) need not vanish on the boundary, while
\(u_\theta/r\) satisfies a homogeneous Neumann boundary condition.
Taking advantage of this Neumann boundary condition, we derive an energy
estimate for \(u_\theta/r\), which, together with
\eqref{eq:inflow} and the weighted energy identity in
Lemma~\ref{lem:hardy}, yields \(u_\theta\equiv0\).

In the absence of swirl, the main difficulty lies in the
possible singularity of \(\omega_\theta/r\) at the vertex.
Starting from \eqref{eq:energy}, we establish the decay of
\(\omega_\theta/r\) at infinity and derive a growth estimate
near the vertex. The growth estimate near the vertex enables us to construct suitable
comparison functions and to show that \(\omega_\theta/r\)
tends to zero as \(x\) approaches the vertex.  The maximum principle, together with the decay at infinity
and the zero limit at the vertex, gives \(\omega_\theta/r\equiv 0\).
The eigenfunction expansion of the velocity potential then yields
\(\bm u\equiv 0\).

\noindent\textbf{Notation.}
Throughout the paper, \(C\) denotes a positive constant that may vary
from line to line. For positive quantities \(a\) and \(b\), we write
\(a\asymp b\) if \(C^{-1}b\leq a\leq Cb\) for some \(C\geq1\).

\section{Preliminaries}\label{sec:preliminaries}

We first establish a Sobolev inequality in \(D_\alpha\).

\begin{lemma}\label{lem:sobolev}
Let \(\bm u\) be smooth in \(D_\alpha\) and up to its boundary away
from the vertex. If \(\bm u\) satisfies \eqref{eq:energy} and
\(\bm u\cdot\bm n=0\) on \(\partial D_\alpha\setminus\{0\}\), then
\begin{equation}\label{eq:sobolev}
 \|\bm u\|_{L^6(D_\alpha)}
 \leq C\|\nabla_x\bm u\|_{L^2(D_\alpha)},
\end{equation}
where \(C\) depends only on \(\alpha\).
\end{lemma}

\begin{proof}
For \(s>0\), let \(A_s:=\{x\in D_\alpha:s/2<\rho<2s\}\) and
\(\Gamma_s:=\{x\in\partial D_\alpha:s/2<\rho<2s\}\).
Writing \(y\) for the variable in \(A_1\), we first claim that
any \(\bm v\in H^1(A_1;\mR^3)\) with
\(\bm v\cdot\bm n=0\) on \(\Gamma_1\) satisfies
\begin{equation}\label{eq:poincare-annulus}
 \|\bm v\|_{L^2(A_1)}\leq C\|\nabla_y\bm v\|_{L^2(A_1)}.
\end{equation}
Otherwise, for each integer \(k\geq1\), there exists
\(\bm v_k\in H^1(A_1;\mR^3)\) such that
\[
 \bm v_k\cdot\bm n=0\quad\text{on }\Gamma_1,\qquad
 \|\bm v_k\|_{L^2(A_1)}>k\|\nabla_y\bm v_k\|_{L^2(A_1)}.
\]
Setting \(\bm w_k=\bm v_k/\|\bm v_k\|_{L^2(A_1)}\), one has
\[
 \bm w_k\cdot\bm n=0\quad\text{on }\Gamma_1,\qquad
 \|\bm w_k\|_{L^2(A_1)}=1,\qquad
 \|\nabla_y\bm w_k\|_{L^2(A_1)}<\frac1k.
\]
Since
\[
\|\bm w_k\|_{H^1(A_1)}^2
=\|\bm w_k\|_{L^2(A_1)}^2
+\|\nabla_y\bm w_k\|_{L^2(A_1)}^2
\leq 1+k^{-2},
\]
the sequence \(\{\bm w_k\}\) is bounded in \(H^1(A_1)\).
Noticing that \(H^1(A_1)\) is a reflexive Banach space, one deduces
that there exists a subsequence, still denoted by \(\{\bm w_k\}\),
and some \(\bm w\in H^1(A_1)\) such that
\[
\bm w_k\rightharpoonup\bm w
\quad\text{in }H^1(A_1).
\]
Moreover, by the compact embedding
\(H^1(A_1)\hookrightarrow\hookrightarrow L^2(A_1)\), one has
\[
\bm w_k\to\bm w
\quad\text{in }L^2(A_1).
\]
It follows from \(\nabla_y\bm w_k\to0\) in \(L^2(A_1)\) that
\(\nabla_y\bm w=0\). By the connectedness of \(A_1\),
\[
 \bm w\equiv\bm c=(c_1,c_2,c_3),\qquad
 |A_1|\,|\bm c|^2=\lim_{k\to\infty}\|\bm w_k\|_{L^2(A_1)}^2=1.
\]
On the other hand, using \(\bm w_k\cdot\bm n=0\) on \(\Gamma_1\)
and the trace theorem, one deduces
\[
 \|\bm c\cdot\bm n\|_{L^2(\Gamma_1)}
 =\|(\bm c-\bm w_k)\cdot\bm n\|_{L^2(\Gamma_1)}
 \leq C\bigl(\|\bm c-\bm w_k\|_{L^2(A_1)}
          +\|\nabla_y\bm w_k\|_{L^2(A_1)}\bigr)\to0.
\]
Thus \(\bm c=0\) since \(0<\alpha<\pi/2\), contradicting
\(|A_1|\,|\bm c|^2=1\). This proves \eqref{eq:poincare-annulus}.

Applying the Sobolev embedding on \(A_1\) and \eqref{eq:poincare-annulus},
one has
\begin{equation}\label{eq:sobolev-annulus}
 \|\bm v\|_{L^6(A_1)}
 \leq C\bigl(\|\bm v\|_{L^2(A_1)}+\|\nabla_y\bm v\|_{L^2(A_1)}\bigr)
 \leq C\|\nabla_y\bm v\|_{L^2(A_1)}.
\end{equation}
For \(s>0\), set \(\bm v(y)=\bm u(sy)\) in \(A_1\).
Since \(s\Gamma_1=\Gamma_s\) and \(\bm n(sy)=\bm n(y)\),
we have \(\bm v\cdot\bm n=0\) on \(\Gamma_1\).
Making the change of variables \(x=sy\), one obtains
\[
 \begin{aligned}
 \|\bm v\|_{L^6(A_1)}^6
 &=\int_{A_1}|\bm u(sy)|^6\,\mathrm{d}y
 =s^{-3}\int_{A_s}|\bm u|^6\dx,\\
 \|\nabla_y\bm v\|_{L^2(A_1)}^2
 &=s^2\int_{A_1}|(\nabla_x\bm u)(sy)|^2\,\mathrm{d}y
 =s^{-1}\int_{A_s}|\nabla_x\bm u|^2\dx.
 \end{aligned}
\]
Combining the above identities with \eqref{eq:sobolev-annulus}, one derives
\[
\int_{A_s}|\bm u|^6\dx
\leq C\left(\int_{A_s}|\nabla_x\bm u|^2\dx\right)^3,
\qquad \forall\,s>0,
\]
where \(C\) is independent of \(s\). Taking \(s=4^j\) in the
above inequality and summing over \(j\in\mathbb Z\), one derives
\begin{align*}
	\int_{D_\alpha}|\bm u|^6\dx
	&=\sum_{j\in\mathbb Z}\int_{A_{4^j}}|\bm u|^6\dx\leq C\sum_{j\in\mathbb Z}
	\left(\int_{A_{4^j}}|\nabla_x\bm u|^2\dx\right)^3
	\leq C\left(\sum_{j\in\mathbb Z}
	\int_{A_{4^j}}|\nabla_x\bm u|^2\dx\right)^3\\
	&=C\left(\int_{D_\alpha}|\nabla_x\bm u|^2\dx\right)^3,
\end{align*}
which proves \eqref{eq:sobolev}.
\end{proof}

In what follows, we denote
\[
\Sigma_\alpha:=\{(r,z)\in\mR^2:r>0,\ |z|<r\tan\alpha\},
\qquad
I:=\left(\frac{\pi}{2}-\alpha,\frac{\pi}{2}+\alpha\right).
\]
Under the change of variables
\[
r=\rho\sin\phi,\qquad z=\rho\cos\phi,
\qquad (\rho,\phi)\in(0,\infty)\times I,
\]
one has
\[
\dmu:=r^3\dr\dz
=\rho^4\sin^3\phi\,\mathrm{d}\rho\,\mathrm{d}\phi.
\]
In the \((r,z)\)-plane, we write \(\nabla=(\partial_r,\partial_z)\)
and \(\Delta=\partial_r^2+\partial_z^2\). Unless otherwise specified,
planar \(L^p\) norms are taken with respect to \(\dr\dz\).
In integrals, norms and suprema, restrictions on \(r\) or \(\rho\)
alone refer to subsets of \(\Sigma_\alpha\).

\Needspace{6\baselineskip}
With this notation, we have the following identity.

\begin{lemma}[Weighted energy identity]\label{lem:hardy}
Let \(f\) be a smooth function on \(\overline{\Sigma_\alpha}\) which
vanishes near the vertex and for all sufficiently large \(\rho\).
Then
\begin{equation}\label{eq:hardy}
 \int_{\Sigma_\alpha}\left(|\nabla f|^2-\frac{9f^2}{4\rho^2}\right)\dmu
 =\int_{\Sigma_\alpha}\frac{|\nabla(\rho^{3/2}f)|^2}{\rho^3}\dmu.
\end{equation}
\end{lemma}

\begin{proof}
Noticing that \(|\nabla\rho|=1\) and
\(\nabla\rho\cdot\nabla f=\partial_\rho f\), one has
\[
 \begin{aligned}
 \frac{|\nabla(\rho^{3/2}f)|^2}{\rho^3}
 =\left|\nabla f+\frac{3f}{2\rho}\nabla\rho\right|^2
 =|\nabla f|^2+\frac{9f^2}{4\rho^2}
   +\frac{3}{2\rho}\partial_\rho(f^2)
 =|\nabla f|^2-\frac{9f^2}{4\rho^2}
   +\frac{3}{2\rho^4}\partial_\rho(\rho^3f^2).
 \end{aligned}
\]
Since \(f\) vanishes for all sufficiently small and all sufficiently
large \(\rho\), one deduces
\[
 \begin{aligned}
 \int_{\Sigma_\alpha}\frac{1}{\rho^4}\partial_\rho(\rho^3f^2)\dmu
 =\int_I\sin^3\phi\int_0^\infty
   \partial_\rho(\rho^3f^2)\,\mathrm{d}\rho\,\mathrm{d}\phi      =\int_I\sin^3\phi\,\bigl[\rho^3f^2\bigr]_0^\infty
   \,\mathrm{d}\phi=0.
 \end{aligned}
\]
Integrating the first identity over \(\Sigma_\alpha\) with respect
to \(\dmu\), one obtains \eqref{eq:hardy}. In particular, no boundary
term arises on the sides of \(\Sigma_\alpha\).
\end{proof}

We next show that \(9/4\) is optimal in the weighted Hardy inequality.
For \(R>2\), let \(\xi_R\) be a smooth cut-off function satisfying
\[
 0\leq\xi_R\leq1,\qquad
 \xi_R\equiv1\quad\text{on }[1,R],\qquad
 \operatorname{supp}\xi_R\subset[1/2,2R],\qquad
 |\rho\xi_R'|\leq C,
\]
where \(C\) is independent of \(R\). By the choice of \(\xi_R\), one has
\[
 \int_0^\infty \rho|\xi_R'|^2\,\mathrm{d}\rho
 \leq C\left(\int_{1/2}^1+\int_R^{2R}\right)
       \frac{\mathrm{d}\rho}{\rho}\leq C,\qquad
 \int_0^\infty \frac{\xi_R^2}{\rho}\,\mathrm{d}\rho
 \geq\int_1^R\frac{\mathrm{d}\rho}{\rho}=\log R.
\]
Applying \eqref{eq:hardy} in Lemma~\ref{lem:hardy} to
\(f_R=\rho^{-3/2}\xi_R(\rho)\) and using the above estimates, we obtain
\[
 0\leq
 \frac{\displaystyle\int_{\Sigma_\alpha}|\nabla f_R|^2\dmu}
      {\displaystyle\int_{\Sigma_\alpha}\frac{f_R^2}{\rho^2}\dmu}
 -\frac94
 =\frac{\displaystyle\int_0^\infty\rho|\xi_R'|^2\,\mathrm{d}\rho}
       {\displaystyle\int_0^\infty\frac{\xi_R^2}{\rho}\,\mathrm{d}\rho}
 \leq\frac{C}{\log R}\longrightarrow0
 \quad\text{as }R\to\infty,
\]
which proves the claim.

For \(x_0\in\mR^2\) and \(s>0\), set
\[
 B_s(x_0):=\{x\in\mR^2:|x-x_0|<s\}.
\]
\begin{samepage}
The next lemma gives a local \(L^\infty\) estimate on disks and half-disks.

\begin{lemma}\label{lem:local}
Let \(B\subset\mR^2\) be a disk or a half-disk of radius \(R\), and
let \(B'\) be the concentric disk or half-disk of radius \(R/2\).
Suppose that \(\bm a\in L^6(B;\mR^2)\) satisfies
\(\|\bm a\|_{L^6(B)}\leq M\) and that \(f\in L^2(B)\) is a classical
solution of
\begin{equation}\label{eq:local-drift}
 -\nu\Delta f+\bm a\cdot\nabla f=0\qquad\text{in }B.
\end{equation}
In the case of a half-disk, assume in addition that \(f\) is smooth
up to the diameter and vanishes there. Then
\[
 \|f\|_{L^\infty(B')}\leq C\|f\|_{L^2(B)},
\]
where \(C\) depends only on \(\nu\), \(R\) and \(M\).
\end{lemma}
\end{samepage}

\begin{proof}
For any even integer \(q\geq2\), set \(v=f^{q/2}\).
Let \(\zeta\) be a smooth cut-off function on \(\overline B\)
vanishing near the circular part of \(\partial B\).
Multiplying \eqref{eq:local-drift} by \(q\zeta^2 f^{q-1}\) and integrating
by parts over \(B\), one derives
\begin{equation}\label{eq:local-energy}
 \frac{4\nu(q-1)}{q}\int_B\zeta^2|\nabla v|^2\dr\dz
 =-\underbrace{4\nu\int_B\zeta v\nabla v\cdot\nabla\zeta\dr\dz}_{I_1}
  -\underbrace{2\int_B\zeta^2v\,\bm a\cdot\nabla v\dr\dz}_{I_2}.
\end{equation}
Here we have used \(f=0\) on the diameter in the half-disk case.
Applying H\"older's and Young's inequalities to \(I_1\) and \(I_2\)
in \eqref{eq:local-energy}, one obtains
\[
 \begin{aligned}
 |I_1|
 &\leq 4\nu\|\zeta\nabla v\|_{L^2(B)}\|v\nabla\zeta\|_{L^2(B)}
 \leq \frac{\nu}{2}\|\zeta\nabla v\|_{L^2(B)}^2+C\|v\nabla\zeta\|_{L^2(B)}^2,\\
 |I_2|
 &\leq 2M\|\zeta v\|_{L^3(B)}\|\zeta\nabla v\|_{L^2(B)}
 \leq \frac{\nu}{2}\|\zeta\nabla v\|_{L^2(B)}^2+C\|\zeta v\|_{L^3(B)}^2.
 \end{aligned}
\]
Since \(4(q-1)/q\geq2\), \eqref{eq:local-energy} yields
\(\|\zeta\nabla v\|_{L^2(B)}^2\leq C(\|v\nabla\zeta\|_{L^2(B)}^2+\|\zeta v\|_{L^3(B)}^2)\).
Applying the Sobolev inequality to \(\zeta v\in H_0^1(B)\), one derives
\begin{equation}\label{eq:local-sobolev}
 \|\zeta v\|_{L^4(B)}^2\leq C\|\nabla(\zeta v)\|_{L^2(B)}^2
 \leq C\bigl(\|v\nabla\zeta\|_{L^2(B)}^2+\|\zeta v\|_{L^3(B)}^2\bigr).
\end{equation}
On the other hand, by H\"older's
and Young's inequality, one has
\[
 C\|\zeta v\|_{L^3(B)}^2
 \leq C\|\zeta v\|_{L^2(B)}^{2/3}\|\zeta v\|_{L^4(B)}^{4/3}
 \leq \tfrac12\|\zeta v\|_{L^4(B)}^2+C\|\zeta v\|_{L^2(B)}^2.
\]
This, together with \eqref{eq:local-sobolev}, gives
\begin{equation}\label{eq:local-iteration}
 \|\zeta v\|_{L^4(B)}^2
 \leq C\bigl(\|v\nabla\zeta\|_{L^2(B)}^2+\|\zeta v\|_{L^2(B)}^2\bigr),
\end{equation}
where \(C\) is independent of \(q\) and \(\zeta\).

For \(j\geq0\), let \(D_j\) be the disk concentric with \(B\) of radius
\(R_j=R(1+2^{-j})/2\). Set \(B_j=B\cap D_j\), \(q_j=2^{j+1}\) and
choose \(\zeta_j\in C_c^\infty(D_j)\) such that
\[
 0\leq\zeta_j\leq1,\qquad \zeta_j\equiv1\quad\text{in }D_{j+1},\qquad
 |\nabla\zeta_j|\leq\frac{C}{R_j-R_{j+1}}\leq\frac{C2^j}{R}.
\]
Recall that \(v=f^{q/2}\), where \(f\in L^2(B)\) is a classical
solution of \eqref{eq:local-drift}. Taking \(q=q_j\) and \(\zeta=\zeta_j\)
in \eqref{eq:local-iteration} and using \(q_{j+1}=2q_j\), one deduces
\[
 \|f\|_{L^{q_{j+1}}(B_{j+1})}^{q_j}
 \leq \|\zeta_j f^{q_j/2}\|_{L^4(B)}^2
 \leq C4^j\int_{B_j}|f|^{q_j}\dr\dz.
\]

Taking the \(q_j\)-th root of the preceding inequality and performing
a standard Moser iteration, one deduces from \(B_0=B\), \(q_0=2\)
and \(B'\subset B_{k+1}\) that
\[
\|f\|_{L^{q_{k+1}}(B')}
\leq \prod_{j=0}^{k}(C4^j)^{1/q_j}\|f\|_{L^2(B)}
\leq C\|f\|_{L^2(B)},
\]
where in the last inequality we have used
\(\sum_{j=0}^{\infty}1/q_j=\sum_{j=0}^{\infty}j/q_j=1\).
The desired estimate follows by letting \(k\to\infty\).
\end{proof}

Finally, we recall a standard div--curl estimate in \(\mR^2\).

\begin{lemma}[Div--curl estimate~{\cite[Theorem~8.1]{Troyanov}}]\label{lem:div-curl}
Let \(1<p<\infty\) and \(\nabla^\perp=(\partial_z,-\partial_r)\).
For any \(\bm v\in W^{1,p}(\mR^2;\mR^2)\), one has
\[
 \|\nabla\bm v\|_{L^p(\mR^2)}
 \leq C_p\Big(\|\nabla\cdot\bm v\|_{L^p(\mR^2)}
 +\|\nabla^\perp\cdot\bm v\|_{L^p(\mR^2)}\Big).
\]
\end{lemma}

\section{Vanishing of the swirl}\label{sec:swirl}

In this section, we show that \(u_\theta\equiv0\) under the assumptions
of Theorem~\ref{thm:main}.

\subsection{The equation for the swirl}
Since \(\bm n=n_r\bm e_r+n_z\bm e_z\) and \(\bm e_\theta\) is tangent
to the boundary, it follows from \eqref{eq:slip} that
\[
 0=2(\mathbb S\bm u\,\bm n)\cdot\bm e_\theta
   =\partial_n u_\theta-\frac{n_r}{r}u_\theta
   =r\partial_n\left(\frac{u_\theta}{r}\right).
\]
On \(\partial\Sigma_\alpha\setminus\{0\}\), we identify \(\bm n\)
with the planar unit outer normal \((n_r,n_z)\).
Set \(w:=u_\theta/r\) and \(\bm b:=(u_r,u_z)\).
By the axisymmetry of \(p\), the \(\theta\)-component of
the momentum equation in \eqref{eq:NS} reduces to
\[
 -\nu\left(\partial_r^2+\frac1r\partial_r+\partial_z^2-\frac1{r^2}\right)
 u_\theta+\bm b\cdot\nabla u_\theta+\frac{u_r}{r}u_\theta=0.
\]
Substituting \(u_\theta=rw\) and dividing by \(r\), we obtain
\begin{equation}\label{eq:swirl}
 \begin{cases}
 -\nu\left(\partial_r^2+\dfrac3r\partial_r+\partial_z^2\right)w
 +\bm b\cdot\nabla w+2\dfrac{u_r}{r}w=0
 &\text{in }\Sigma_\alpha,\\[4pt]
 \partial_n w=0 &\text{on }\partial\Sigma_\alpha\setminus\{0\}.
 \end{cases}
\end{equation}

\subsection{Energy estimate}
We first show that \(\rho^{3/2}w\) is constant in \(\Sigma_\alpha\).
It will then follow from \eqref{eq:energy} that \(w\equiv0\).
Noticing that
\[
 \left(\partial_r^2+\frac3r\partial_r+\partial_z^2\right)w
 =\frac1{r^3}\nabla\cdot(r^3\nabla w),
\]
we rewrite the first equation in \eqref{eq:swirl} as
\begin{equation*}\tag{\ref*{eq:swirl}\ensuremath{{}^\prime}}\label{eq:swirl-div}
 -\frac{\nu}{r^3}\nabla\cdot(r^3\nabla w)
 +\bm b\cdot\nabla w+2\frac{u_r}{r}w=0
 \qquad\text{in }\Sigma_\alpha.
\end{equation*}

For \(0<2\varepsilon<R\), let \(\chi=\chi(r)\) be a smooth cut-off
function satisfying \(0\leq\chi\leq1\) and
\[
 \chi(r)=
 \begin{cases}
  1,&2\varepsilon\leq r\leq R,\\
  0,&r\leq\varepsilon\ \text{or }r\geq2R,
 \end{cases}
 \qquad
 \chi'\leq0\ \text{on }(R,2R),\qquad |r\chi'|\leq C,
\]
where \(C\) is independent of \(\varepsilon\) and \(R\).
Multiplying \eqref{eq:swirl-div} by \(\chi^2w\) and integrating over
\(\Sigma_\alpha\) with respect to \(\dmu\), one derives
\begin{equation}\label{eq:swirl-test}
 \underbrace{-\nu\int_{\Sigma_\alpha}
       \chi^2w\,\nabla\cdot(r^3\nabla w)\dr\dz}_{I_1}
 +\underbrace{\int_{\Sigma_\alpha}
       \chi^2w\,\bm b\cdot\nabla w\dmu}_{I_2}
 +2\,\underbrace{\int_{\Sigma_\alpha}
       \frac{u_r}{r}(\chi w)^2\dmu}_{I_3}=0.
\end{equation}

For \(I_1\), we first notice that
\[
\nabla w\cdot\nabla(\chi^2w)
=\chi^2|\nabla w|^2+2\chi w\nabla w\cdot\nabla\chi
=|\nabla(\chi w)|^2-w^2|\chi'|^2.
\]
Integrating by parts and using the above identity together with
the boundary condition \(\partial_n w=0\) in \eqref{eq:swirl},
one derives
\begin{equation}\label{eq:swirl-diffusion}
	I_1=\nu\int_{\Sigma_\alpha}\nabla w\cdot\nabla(\chi^2w)\dmu
	=\nu\int_{\Sigma_\alpha}|\nabla(\chi w)|^2\dmu
	-\nu\int_{\Sigma_\alpha}w^2|\chi'|^2\dmu.
\end{equation}
To evaluate \(I_2\), we first observe that the divergence-free
condition in \eqref{eq:NS} gives
\[
 \nabla\cdot(r^3\bm b)
 =r^2\underbrace{\big[\partial_r(ru_r)+\partial_z(ru_z)\big]}_{=\,0}
  +2r^2u_r=2r^2u_r.
\]
Moreover, by \eqref{eq:slip}, \(\bm b\cdot\bm n=u_rn_r+u_zn_z=0\)
on \(\partial\Sigma_\alpha\setminus\{0\}\). Thus, integration by parts yields
\begin{equation}\label{eq:swirl-convection}
 \begin{aligned}
 I_2&=\frac12\int_{\Sigma_\alpha}\chi^2\bm b\cdot\nabla(w^2)\dmu
      =-\frac12\int_{\Sigma_\alpha}w^2\nabla\cdot(r^3\chi^2\bm b)\dr\dz\\
    &=-\frac12\int_{\Sigma_\alpha}\chi^2w^2\nabla\cdot(r^3\bm b)\dr\dz
      -\int_{\Sigma_\alpha}\chi w^2\bm b\cdot\nabla\chi\dmu\\
    &=-I_3-\int_{\Sigma_\alpha}\chi\chi'u_rw^2\dmu.
 \end{aligned}
\end{equation}
Here we have used \(\bm b\cdot\nabla\chi=u_r\chi'\) in the last equality.
Substituting \eqref{eq:swirl-diffusion} and \eqref{eq:swirl-convection}
into \eqref{eq:swirl-test} and recalling that \(\chi'\) is supported in
\([\varepsilon,2\varepsilon]\cup[R,2R]\), we obtain
\begin{equation}\label{eq:cutoff}
 \begin{aligned}
 \nu\int_{\Sigma_\alpha}|\nabla(\chi w)|^2\dmu
  &+\int_{\Sigma_\alpha}\frac{u_r}{r}(\chi w)^2\dmu\\
 &\quad=\underbrace{\nu\int_{\Sigma_\alpha}w^2|\chi'|^2\dmu}_{J_1}
  +\underbrace{\int_{\varepsilon<r<2\varepsilon}
       \chi\chi'u_rw^2\dmu}_{J_2}
  +\underbrace{\int_{R<r<2R}\chi\chi'u_rw^2\dmu}_{J_3}.
 \end{aligned}
\end{equation}

Since \(\rho\cos\alpha\leq r\leq\rho\), \(\chi w\) vanishes near the
vertex and for all sufficiently large \(\rho\). Applying the weighted
energy identity in Lemma~\ref{lem:hardy} to \(\chi w\), we rewrite
\eqref{eq:cutoff} as
\begin{equation}\label{eq:swirl-bound}
 \nu\int_{\Sigma_\alpha}
   \frac{|\nabla(\rho^{3/2}\chi w)|^2}{\rho^3}\dmu
 +\int_{\Sigma_\alpha}
   \underbrace{\left(\frac{9\nu}{4\rho^2}+\frac{u_r}{r}\right)}_{\geq\,0}
   (\chi w)^2\dmu
 =J_1+J_2+J_3.
\end{equation}
Here the second term on the left-hand side is nonnegative by
\eqref{eq:inflow}. It thus suffices to show that the right-hand side
of \eqref{eq:swirl-bound} tends to zero as \(\varepsilon\to0\) and
\(R\to\infty\).

We first estimate \(J_1\). Noticing that
\[
 |\nabla_x\bm u|^2\geq\frac{|\partial_\theta\bm u|^2}{r^2}
 =\frac{u_r^2+u_\theta^2}{r^2},
\]
we deduce from \(w=u_\theta/r\) and \eqref{eq:energy} that
\begin{equation}\label{eq:integrability}
 \int_{\Sigma_\alpha}\frac{w^2}{\rho^2}\dmu
 \leq\int_{\Sigma_\alpha}\frac{w^2}{r^2}\dmu
 =\frac1{2\pi}\int_{D_\alpha}\frac{u_\theta^2}{r^2}\dx
 \leq\frac1{2\pi}\int_{D_\alpha}|\nabla_x\bm u|^2\dx<\infty.
\end{equation}
This, together with \(|r\chi'|\leq C\), implies
\[
 J_1\leq C\nu\left(\int_{\varepsilon<r<2\varepsilon}
                +\int_{R<r<2R}\right)\frac{w^2}{r^2}\dmu
 \longrightarrow0\qquad\text{as }\varepsilon\to0,\ R\to\infty.
\]

For \(J_2\), set \(E_\varepsilon:=D_\alpha\cap\{\varepsilon<r<2\varepsilon\}\).
Since \(|E_\varepsilon|\leq C\varepsilon^3\), H\"older's inequality
and \eqref{eq:sobolev} in Lemma~\ref{lem:sobolev} yield
\[
 \begin{aligned}
 |J_2|=\frac1{2\pi}\left|\int_{E_\varepsilon}
              \chi\chi'u_ru_\theta^2\dx\right|
 &\leq\frac{C}{\varepsilon}\int_{E_\varepsilon}|\bm u|^3\dx\\
 &\leq\frac{C}{\varepsilon}|E_\varepsilon|^{1/2}
       \|\bm u\|_{L^6(D_\alpha)}^3
 \leq C\varepsilon^{1/2}\|\nabla_x\bm u\|_{L^2(D_\alpha)}^3
 \longrightarrow0\qquad\text{as }\varepsilon\to0.
 \end{aligned}
\]
Finally, to estimate \(J_3\) from above, we make use of the fact that
\(\chi\) depends only on \(r\) and \(\chi'\leq0\) on \((R,2R)\).
Indeed, by \eqref{eq:inflow}, one has
\[
 \begin{aligned}
 J_3=\int_{R<r<2R}\chi|r\chi'|\left(-\frac{u_r}{r}\right)w^2\dmu
    \leq\frac{9\nu}{4}\int_{R<r<2R}
           \chi|r\chi'|\frac{w^2}{\rho^2}\dmu
     \leq C\nu\int_{R<r<2R}\frac{w^2}{\rho^2}\dmu.
 \end{aligned}
\]
The last integral tends to zero as \(R\to\infty\) by \eqref{eq:integrability}.

Now let \(K\) be any compact subset of \(\Sigma_\alpha\). For
\(\varepsilon\) sufficiently small and \(R\) sufficiently large,
\(\chi=1\) on \(K\). Combining \eqref{eq:swirl-bound} with the above
estimates for \(J_1\), \(J_2\) and \(J_3\), we obtain
\[
 0\leq\nu\int_K\frac{|\nabla(\rho^{3/2}w)|^2}{\rho^3}\dmu
 \leq J_1+|J_2|+C\nu\int_{R<r<2R}\frac{w^2}{\rho^2}\dmu
 \longrightarrow0\qquad(\varepsilon\to0,\ R\to\infty).
\]
Since \(K\) is arbitrary, \(\nabla(\rho^{3/2}w)=0\) in \(\Sigma_\alpha\).
By the connectedness of \(\Sigma_\alpha\), we have \(w=c\rho^{-3/2}\)
for some constant \(c\). If \(c\neq0\), then
\[
 \int_{\Sigma_\alpha}\frac{w^2}{\rho^2}\dmu
 =c^2\int_I\sin^3\phi\,\mathrm{d}\phi
       \int_0^\infty\frac{\mathrm{d}\rho}{\rho}=\infty,
\]
contradicting \eqref{eq:integrability}. Hence \(c=0\), which proves
\(u_\theta\equiv0\) in \(D_\alpha\).

\section{Axisymmetric flows without swirl}\label{sec:noswirl}

The vanishing of \(u_\theta\) established in Section~\ref{sec:swirl}
reduces the proof of Theorem~\ref{thm:main} to the following proposition.

\begin{prop}\label{prop:noswirl}
Let \((\bm u,p)\) be a classical axisymmetric solution of
\eqref{eq:NS}--\eqref{eq:slip}, smooth up to the boundary away from
the vertex. Assume that \(\bm u\) satisfies \eqref{eq:energy}.
If \(u_\theta\equiv0\), then \(\bm u\equiv0\) in \(D_\alpha\).
\end{prop}

\begin{proof}
Since \(u_\theta\equiv0\), we have \(\omega_r=\omega_z=0\) and hence
\[
 \bm\omega=\omega_\theta\bm e_\theta,\qquad
 \omega_\theta=\partial_z u_r-\partial_r u_z.
\]
To derive the boundary condition for \(\omega_\theta\), we denote
\[
\bm\tau:=(-n_z,n_r),\qquad
u_n:=\bm b\cdot\bm n,\qquad
u_\tau:=\bm b\cdot\bm\tau.
\]
Noticing that both \(\bm n\) and \(\bm\tau\) are constant on each
side of \(\Sigma_\alpha\), one deduces from \eqref{eq:slip} that
\[
u_n=0,\qquad \partial_n u_\tau+\partial_\tau u_n=0
\quad\text{on }\partial\Sigma_\alpha\setminus\{0\}.
\]
Consequently,
\[
\omega_\theta
=\partial_\tau u_n-\partial_n u_\tau
=2\partial_\tau u_n=0
\quad\text{on }\partial\Sigma_\alpha\setminus\{0\}.
\]

It follows from \eqref{eq:NS} that the azimuthal vorticity
\(\omega_\theta\) satisfies
\[
-\nu\left(\partial_r^2+\frac{1}{r}\partial_r
+\partial_z^2-\frac{1}{r^2}\right)\omega_\theta
+\bm b\cdot\nabla\omega_\theta
-\frac{u_r}{r}\omega_\theta=0.
\]
Setting \(\Omega:=\omega_\theta/r\), we obtain the following
boundary value problem
\begin{equation}\label{eq:Omega}
	\begin{cases}
		\displaystyle
		-\nu\left(\partial_r^2+\frac{3}{r}\partial_r
		+\partial_z^2\right)\Omega+\bm b\cdot\nabla\Omega=0
		&\text{in }\Sigma_\alpha,\\[6pt]
		\Omega=0
		&\text{on }\partial\Sigma_\alpha\setminus\{0\}.
	\end{cases}
\end{equation}

\subsection{Estimates of the vorticity and the velocity}
We first estimate \(\Omega\) at infinity and near the vertex.
By Lemma~\ref{lem:sobolev} and \eqref{eq:energy}, we have
\begin{equation}\label{eq:global}
 \|\bm u\|_{L^6(D_\alpha)}+\|\omega_\theta\|_{L^2(D_\alpha)}
 \leq C\|\nabla_x\bm u\|_{L^2(D_\alpha)}<\infty.
\end{equation}

For \(x_0\in\Sigma_\alpha\), choose \(y_0\in\partial\Sigma_\alpha\) such that
\[
 |x_0-y_0|=\operatorname{dist}(x_0,\partial\Sigma_\alpha).
\]
If \(0<3s<|x_0|\sin\alpha\), then \(B_{3s}(x_0)\) meets at most
one side of \(\Sigma_\alpha\). To apply Lemma~\ref{lem:local}, we set
\[
 (B,B')=
 \begin{cases}
 (B_s(x_0),\,B_{s/2}(x_0)), & |x_0-y_0|\geq s,\\[3pt]
 (B_{2s}(y_0)\cap\Sigma_\alpha,\,B_s(y_0)\cap\Sigma_\alpha),
 & |x_0-y_0|<s.
 \end{cases}
\]
Since \(B_{2s}(y_0)\subset B_{3s}(x_0)\) whenever \(|x_0-y_0|<s\),
we have in either case
\[
 x_0\in B'\subset B\subset B_{3s}(x_0)\cap\Sigma_\alpha.
\]

For \(R\) sufficiently large, take \(s=1\).
For any \(x_0\in\Sigma_\alpha\cap\{\rho=R\}\), we then have
\[
 x_0\in B'\subset B\subset B_3(x_0)\cap\Sigma_\alpha
 \subset\Sigma_\alpha\cap\{R-3<\rho<R+3\}.
\]
The first equation in \eqref{eq:Omega} takes the form
\eqref{eq:local-drift} in Lemma~\ref{lem:local} with
\[
 f=\Omega,\qquad \bm a=\left(u_r-\frac{3\nu}{r},u_z\right).
\]
Since \(\rho\cos\alpha\leq r\leq\rho\), one has \(r\asymp R\) in \(B\).
In view of \(|B|\leq C\) and the axisymmetry of \(\bm u\), we deduce
from \eqref{eq:global} that
\[
\begin{aligned}
	\|\bm a\|_{L^6(B)}
	&\leq \|\bm b\|_{L^6(B)}
	+3\nu\left\|\frac{1}{r}\right\|_{L^6(B)}\leq CR^{-1/6}
	\left(\int_B|\bm u|^6r\dr\dz\right)^{1/6}
	+C\nu R^{-1}\\
	&\leq CR^{-1/6}
	\left(\int_{\Sigma_\alpha}|\bm u|^6r\dr\dz\right)^{1/6}
	+C\nu R^{-1}
	=\frac{C}{(2\pi R)^{1/6}}\|\bm u\|_{L^6(D_\alpha)}
	+C\nu R^{-1}\leq C.
\end{aligned}
\]
On the other hand, recalling that \(\Omega=\omega_\theta/r\),
one derives
\[
\begin{aligned}
	\|\Omega\|_{L^2(B)}^2
	=\int_B\frac{|\omega_\theta|^2}{r^3}\,r\dr\dz
	\leq CR^{-3}\int_B|\omega_\theta|^2r\dr\dz
	\leq CR^{-3}\|\omega_\theta\|_{L^2(D_\alpha)}^2.
\end{aligned}
\]
Since \(\Omega=0\) on \(\partial\Sigma_\alpha\setminus\{0\}\),
Lemma~\ref{lem:local} yields
\[
 |\Omega(x_0)|\leq\|\Omega\|_{L^\infty(B')}
 \leq C\|\Omega\|_{L^2(B)},
\]
where \(C\) is independent of \(x_0\) and \(R\).
Combining the above estimates, we obtain
\begin{equation}\label{eq:Omega-far}
 \sup_{\rho=R}|\Omega|\leq CR^{-3/2}\|\omega_\theta\|_{L^2(D_\alpha)}
 \longrightarrow0\qquad\text{as }R\to\infty.
\end{equation}

We next estimate \(\Omega\) near the vertex. To deal with the
singular coefficient \(3\nu/r\) in \eqref{eq:Omega}, we make use of
the scaling invariance of the Navier--Stokes equations to rescale
the annular sector \(\delta/2<\rho<2\delta\) to the fixed one
\(1/2<\rho<2\). For \(0<\delta\leq1\), define
\(\bm U=(U_r,U_z)\) and \(H\) by
\begin{equation}\label{eq:UH-def}
\begin{aligned}
	\bm U(r,z)&:=\delta\bm b(\delta r,\delta z),\\
	H(r,z)&:=\delta^3\Omega(\delta r,\delta z)
	=\frac{\delta^2}{r}\omega_\theta(\delta r,\delta z)
	=\frac{\partial_z U_r-\partial_r U_z}{r}.
\end{aligned}
\end{equation}
It then follows from \eqref{eq:Omega} that
\[
\begin{cases}
	-\nu(\partial_r^2+\partial_z^2)H
	+\left(U_r-\dfrac{3\nu}{r},U_z\right)\cdot\nabla H=0
	&\text{in }\Sigma_\alpha,\\[5pt]
	H=0
	&\text{on }\partial\Sigma_\alpha\setminus\{0\}.
\end{cases}
\]

With \(A_\delta\) as in the proof of Lemma~\ref{lem:sobolev},
we make the change of variables
\[
(\widetilde r,\widetilde z)=(\delta r,\delta z),\qquad
r\dr\dz=\delta^{-3}\widetilde r\,
\mathrm{d}\widetilde r\,\mathrm{d}\widetilde z.
\]
Recalling that \(u_\theta\equiv0\), one obtains
\[
\begin{aligned}
	2\pi\int_{1/2<\rho<2}|\bm U|^6r\dr\dz
	=2\pi\delta^6\int_{1/2<\rho<2}
	|\bm b(\delta r,\delta z)|^6r\dr\dz
	=\delta^3\int_{A_\delta}|\bm u|^6\dx.
\end{aligned}
\]
On the other hand, in view of
\[
rH(r,z)=\delta^2\omega_\theta(\delta r,\delta z),
\qquad |H|^2\dmu=|rH|^2r\dr\dz,
\]
the same change of variables yields
\[
\begin{aligned}
	2\pi\int_{1/2<\rho<2}|H|^2\dmu
	=2\pi\delta^4\int_{1/2<\rho<2}
	|\omega_\theta(\delta r,\delta z)|^2r\dr\dz
	=\delta\int_{A_\delta}|\omega_\theta|^2\dx.
\end{aligned}
\]
Since \(\frac12\cos\alpha\leq r\leq2\) for \(1/2<\rho<2\),
the above identities imply
\begin{equation}\label{eq:scaling}
	\|\bm U\|_{L^6(1/2<\rho<2)}
	\leq C\delta^{1/2}\|\bm u\|_{L^6(A_\delta)},\qquad
	\|H\|_{L^2(1/2<\rho<2)}
	\leq C\delta^{1/2}\|\omega_\theta\|_{L^2(A_\delta)}.
\end{equation}
To apply Lemma~\ref{lem:local} to \(H\), we take
\(\bm a=(U_r-3\nu/r,U_z)\). It follows from \eqref{eq:global}
and \eqref{eq:scaling} that, uniformly in \(0<\delta\leq1\),
\[
 \|\bm a\|_{L^6(1/2<\rho<2)}
 \leq \|\bm U\|_{L^6(1/2<\rho<2)}+C\nu
 \leq C\delta^{1/2}\|\bm u\|_{L^6(A_\delta)}+C\nu\leq C.
\]

Fix \(s>0\) such that \(3s<\min\{\tfrac14,\tfrac34\sin\alpha\}\).
For any \(x_0\in\Sigma_\alpha\cap\{3/4\leq\rho\leq3/2\}\), we have
\[
 \frac12<|x_0|-3s<|x_0|+3s<2,\qquad 3s<|x_0|\sin\alpha.
\]
Choosing \(B\) and \(B'\) as in the proof of \eqref{eq:Omega-far}, we obtain
\[
 x_0\in B'\subset B\subset B_{3s}(x_0)\cap\Sigma_\alpha
 \subset\Sigma_\alpha\cap\{1/2<\rho<2\}.
\]
Since \(H=0\) on \(\partial\Sigma_\alpha\setminus\{0\}\),
Lemma~\ref{lem:local} yields
\[
 |H(x_0)|\leq\|H\|_{L^\infty(B')}
 \leq C\|H\|_{L^2(B)},
\]
where \(C\) is independent of \(x_0\) and \(\delta\).
This, together with \eqref{eq:scaling}, yields
\begin{equation}\label{eq:H}
	\sup_{3/4\leq\rho\leq3/2}|H|
	\leq C\|H\|_{L^2(1/2<\rho<2)}
	\leq C\delta^{1/2}\|\omega_\theta\|_{L^2(A_\delta)}.
\end{equation}
It follows from \eqref{eq:UH-def} and \eqref{eq:H} that
\begin{equation}\label{eq:Omega-tip}
	\delta^{5/2}\sup_{\rho=\delta}|\Omega|
	=\delta^{-1/2}\sup_{\rho=1}|H|
	\leq C\|\omega_\theta\|_{L^2(A_\delta)}
	\longrightarrow0\qquad\text{as }\delta\to0,
\end{equation}
where we have used \eqref{eq:global} and the absolute continuity
of the Lebesgue integral.

To verify that \(\rho^{-5/2}\) is a supersolution of the first equation
in \eqref{eq:Omega} near the vertex, we next show that
\(\rho|\bm b|\to0\) as \(\rho\to0\).
It follows from \(\eqref{eq:NS}_2\) and \eqref{eq:UH-def} that
\[
 \nabla\cdot\bm U=\partial_r U_r+\partial_z U_z=-\frac{U_r}{r},
 \qquad
 \nabla^\perp\cdot\bm U=\partial_z U_r-\partial_r U_z=rH.
\]
For any \(x_0\in\Sigma_\alpha\cap\{\rho=1\}\), choose \(B\) and \(B'\)
as in the proof of \eqref{eq:H}. Since \(3s<1/4\), we have
\[
 x_0\in B'\subset B\subset B_{3s}(x_0)\cap\Sigma_\alpha
 \subset\Sigma_\alpha\cap\{3/4<\rho<3/2\}.
\]
If \(B\) is a half-disk, \eqref{eq:slip} and \eqref{eq:UH-def}
give \(U_n:=\bm U\cdot\bm n=0\) on its diameter.
We extend \(U_\tau:=\bm U\cdot\bm\tau\) evenly and \(U_n\) oddly
across the diameter.
In either case, choose a smooth cut-off function \(\zeta\)
compactly supported in the full disk such that
\[
0\leq\zeta\leq1,\qquad
\zeta\equiv1\quad\text{in }B',\qquad
|\nabla\zeta|\leq C/s.
\]
Applying Lemma~\ref{lem:div-curl} to \(\zeta\bm U\) with \(p=6\)
and noticing that \(r\asymp1\) in \(B\), one derives
\[
\begin{aligned}
	\|\bm U\|_{W^{1,6}(B')}
	&\leq \|\bm U\|_{L^6(B)}
	+\|\nabla(\zeta\bm U)\|_{L^6(\mR^2)}\\
	&\leq C\Big(
	\|\nabla\cdot\bm U\|_{L^6(B)}
	+\|\nabla^\perp\cdot\bm U\|_{L^6(B)}
	+s^{-1}\|\bm U\|_{L^6(B)}\Big)\\
	&\leq C\Big(\|\bm U\|_{L^6(B)}+\|H\|_{L^6(B)}\Big),
\end{aligned}
\]
where we have used the fact that \(s\) is fixed. By the Sobolev embedding
\(W^{1,6}(B')\hookrightarrow L^\infty(B')\), one derives
\[
 |\bm U(x_0)|\leq C\|\bm U\|_{W^{1,6}(B')}
 \leq C\Big(\|\bm U\|_{L^6(1/2<\rho<2)}
 +\sup_{3/4\leq\rho\leq3/2}|H|\Big).
\]
This, together with \eqref{eq:scaling} and \eqref{eq:H}, yields
\begin{equation}\label{eq:velocity-tip}
	\delta\sup_{\rho=\delta}|\bm b|
	=\sup_{\rho=1}|\bm U|
	\leq C\delta^{1/2}
	\Big(\|\bm u\|_{L^6(A_\delta)}
	+\|\omega_\theta\|_{L^2(A_\delta)}\Big)
	\longrightarrow0\qquad\text{as }\delta\to0.
\end{equation}

\subsection{Vanishing of the vorticity}
Since \(\Omega\) vanishes on both sides of \(\Sigma_\alpha\) and tends
to zero at infinity by \eqref{eq:Omega-far}, the maximum principle
reduces the proof of \(\Omega\equiv0\) to showing that \(\Omega\) tends
to zero at the vertex. We shall prove that \(\Omega=O(\rho^\beta)\)
as \(\rho\to0\) for some \(\beta>0\).

To control \(|\Omega|\) on the inner arc \(\rho=\delta\), we observe
from \eqref{eq:Omega-tip} that
\[
|\Omega|\leq
\underbrace{\left(\delta^{5/2}\sup_{\rho=\delta}|\Omega|\right)}
_{=\,o(1)\ \text{as }\delta\to0}\rho^{-5/2}
\qquad\text{on }\rho=\delta.
\]
We are thus led to verify that \(\rho^{-5/2}\) is a supersolution
of the first equation in \eqref{eq:Omega} near the vertex.

In spherical coordinates, one has
\[
\partial_r^2+\frac3r\partial_r+\partial_z^2
=\partial_\rho^2+\frac4\rho\partial_\rho
+\frac1{\rho^2}\left(\partial_\phi^2
+3\cot\phi\,\partial_\phi\right).
\]
Substituting \(\rho^{-5/2}\) for \(\Omega\) on the left-hand side
of \(\eqref{eq:Omega}_1\) and using \eqref{eq:velocity-tip}, we obtain
\begin{equation}\label{eq:singular-barrier}
	-\nu\left(\partial_r^2+\frac3r\partial_r+\partial_z^2\right)\rho^{-5/2}
	+\bm b\cdot\nabla(\rho^{-5/2})
	=\rho^{-9/2}
	\left[\frac{5\nu}{4}-\frac52
	\underbrace{(ru_r+zu_z)}_{=\,o(1)}\right]>0
\end{equation}
for all sufficiently small \(\rho>0\).

To control \(|\Omega|\) on the outer arc, we seek a positive
supersolution of the form \(\rho^\beta h(\phi)\) with \(\beta>0\)
so that it vanishes at the vertex. Noticing that
\[
\left(\partial_r^2+\frac3r\partial_r+\partial_z^2\right)(\rho^\beta h)
=\rho^{\beta-2}\left[\beta(\beta+3)h+h''+3\cot\phi\,h'\right],
\]
we are led to choose
\[
h(\phi):=1+\tan^2\alpha-\cot^2\phi.
\]
A direct calculation yields
\[
1\leq h\leq\frac1{\cos^2\alpha},\qquad
h''+3\cot\phi\,h'
=\frac{(\sin^3\phi\,h')'}{\sin^3\phi}
=-\frac2{\sin^2\phi}.
\]
Taking \(\beta>0\) sufficiently small such that
\(\beta(\beta+3)\leq\cos^2\alpha\), we have
\[
\beta(\beta+3)h\leq1,\qquad
|\bm b\cdot\nabla(\rho^\beta h)|
\leq C\rho^{\beta-2}
\underbrace{\rho|\bm b|}_{=\,o(1)}
=o(\rho^{\beta-2}),
\]
where we have used \eqref{eq:velocity-tip}. 
Substituting \(\rho^\beta h\) for \(\Omega\) on the left-hand side
of \(\eqref{eq:Omega}_1\), one derives
\begin{equation}\label{eq:decaying-barrier}
	-\nu\left(\partial_r^2+\frac3r\partial_r+\partial_z^2\right)(\rho^\beta h)
	+\bm b\cdot\nabla(\rho^\beta h)
	=\rho^{\beta-2}
	\left[\nu\underbrace{\left(\frac2{\sin^2\phi}
		-\beta(\beta+3)h\right)}_{\geq\,1}+o(1)\right]>0
\end{equation}
for all sufficiently small \(\rho>0\).

Fix \(R_0>0\) sufficiently small such that \eqref{eq:singular-barrier}
and \eqref{eq:decaying-barrier} hold for \(0<\rho\leq R_0\).
Since \(h\geq1\), we may choose \(C>0\) such that
\[
CR_0^\beta h(\phi)\geq CR_0^\beta
\geq \sup_{\rho=R_0}|\Omega|.
\]
For any \(0<\delta<R_0\), noticing that
\(r\geq\delta\cos\alpha\) in
\(\Sigma_\alpha\cap\{\delta<\rho<R_0\}\) and
\(\Omega=0\) on \(\partial\Sigma_\alpha\setminus\{0\}\),
we deduce from the comparison principle and
\eqref{eq:singular-barrier}--\eqref{eq:decaying-barrier} that
\begin{equation}\label{eq:Omega-comparison}
	|\Omega|\leq
	\underbrace{C\rho^\beta h(\phi)}
	_{\geq\,|\Omega|\ \text{on }\rho=R_0}
	+
	\underbrace{\left(\frac{\delta}{\rho}\right)^{5/2}
		\sup_{\rho=\delta}|\Omega|}
	_{\geq\,|\Omega|\ \text{on }\rho=\delta}
	\qquad\text{for }\delta<\rho<R_0.
\end{equation}

For each fixed \(0<\rho<R_0\), it follows from
\eqref{eq:Omega-tip} that
\[
\left(\frac{\delta}{\rho}\right)^{5/2}
\sup_{\rho=\delta}|\Omega|
=\rho^{-5/2}
\underbrace{\left(\delta^{5/2}\sup_{\rho=\delta}|\Omega|\right)}
_{=\,o(1)}
\longrightarrow0\qquad\text{as }\delta\to0.
\]
Since \(C\) is independent of \(\delta\), letting \(\delta\to0\)
in \eqref{eq:Omega-comparison}, one obtains
\begin{equation}\label{eq:Omega-decay}
	|\Omega(r,z)|\leq C\rho^\beta h(\phi)
	\leq\frac{C\rho^\beta}{\cos^2\alpha}
	\longrightarrow0\qquad\text{as }\rho\to0.
\end{equation}

Finally, applying the maximum principle to \(\pm\Omega\) in
\(\Sigma_\alpha\cap\{\delta<\rho<R\}\) and making use of the
boundary condition in \eqref{eq:Omega}, we obtain
\[
\sup_{\delta<\rho<R}|\Omega|
\leq\max\left\{
\sup_{\rho=\delta}|\Omega|,\,
\sup_{\rho=R}|\Omega|
\right\}.
\]
Letting \(\delta\to0\) and \(R\to\infty\), we conclude from
\eqref{eq:Omega-decay} and \eqref{eq:Omega-far} that
\[
\Omega\equiv0
\qquad\text{and hence}\qquad
\omega_\theta=r\Omega\equiv0
\quad\text{in }\Sigma_\alpha.
\]

\subsection{Vanishing of the velocity}
Since \(\Sigma_\alpha\) is simply connected and
\(\partial_z u_r-\partial_r u_z=\omega_\theta\equiv0\), there exists
a velocity potential \(\psi=\psi(r,z)\) such that
\[
 \partial_r\psi=u_r,\qquad \partial_z\psi=u_z.
\]
Extending \(\psi\) to \(D_\alpha\) by axisymmetry and recalling that
\(u_\theta\equiv0\), we have \(\bm u=\nabla_x\psi\).
It follows from \(\eqref{eq:NS}_2\), \eqref{eq:slip} and
\eqref{eq:global} that
\[
 \Delta_x\psi=0\quad\text{in }D_\alpha,\qquad
 \partial_n\psi=0\quad\text{on }\partial D_\alpha\setminus\{0\},
 \qquad \nabla_x\psi\in L^6(D_\alpha).
\]
In spherical coordinates, the above Neumann problem reads
\begin{equation}\label{eq:potential}
 \begin{cases}
 \displaystyle\partial_\rho(\rho^2\partial_\rho\psi)
 +\dfrac1{\sin\phi}\partial_\phi(\sin\phi\,\partial_\phi\psi)=0
 &\text{in }(0,\infty)\times I,\\[4pt]
 \partial_\phi\psi=0 &\text{on }(0,\infty)\times\partial I.
 \end{cases}
\end{equation}

Consider the angular Neumann problem
\[
 -(\sin\phi\,Y_j')'=\lambda_j\sin\phi\,Y_j\quad\text{in }I,\qquad
 Y_j'=0\quad\text{on }\partial I.
\]
Since \(\sin\phi\geq\cos\alpha>0\) on \(\overline I\), the
Sturm--Liouville expansion theorem \cite[Theorem~5.11]{Teschl}
yields an orthonormal basis \(\{Y_j\}_{j=0}^\infty\) of
\(L^2(I,\sin\phi\,\mathrm{d}\phi)\). Integrating by parts, we obtain
\[
 \lambda_j=\int_I|Y_j'|^2\sin\phi\,\mathrm{d}\phi\geq0.
\]
Since constants solve the problem for \(\lambda=0\), we have
\(0=\lambda_0<\lambda_1<\cdots\), with \(Y_0\) constant.

For each \(\rho>0\), \(\psi(\rho,\cdot)\in C^2(\overline I)\)
satisfies \(\eqref{eq:potential}_2\). Hence, uniformly on \(\overline I\),
\[
 \psi(\rho,\phi)=\sum_{j=0}^\infty a_j(\rho)Y_j(\phi),\qquad
 a_j(\rho):=\int_I\psi(\rho,\phi)Y_j(\phi)\sin\phi\,\mathrm{d}\phi.
\]
Multiplying \(\eqref{eq:potential}_1\) by \(Y_j\sin\phi\) and
integrating by parts twice over \(I\), one derives
\[
 \rho^2a_j''+2\rho a_j'-\lambda_j a_j
 =(\rho^2 a_j')'-\lambda_j a_j
 =\big[\sin\phi\,(\psi Y_j'-Y_j\partial_\phi\psi)
   \big]_{\pi/2-\alpha}^{\pi/2+\alpha}=0,
\]
where we have used \(\partial_\phi\psi=Y_j'=0\) on \(\partial I\).
Solving the characteristic equation \(s(s+1)=\lambda_j\), we obtain
\begin{equation}\label{eq:radial-mode}
 a_j(\rho)=c_j\rho^{s_j}+d_j\rho^{-s_j-1},\qquad
 s_j=\frac{\sqrt{1+4\lambda_j}-1}{2}\geq0.
\end{equation}

We \textbf{claim} that \(d_j=0\) for \(j\geq0\) and \(c_j=0\) for \(j\geq1\).
Indeed, by the normalization of \(Y_j\) and H\"older's inequality,
we have
\[
 \begin{aligned}
 |a_j'(\rho)|^6
 =\left|\int_I\partial_\rho\psi\,Y_j\sin\phi\,\mathrm{d}\phi\right|^6
 \leq\left(\int_I|\partial_\rho\psi|^2\sin\phi\,\mathrm{d}\phi\right)^3
 \leq C\int_I|\partial_\rho\psi|^6\sin\phi\,\mathrm{d}\phi.
 \end{aligned}
\]
Multiplying by \(\rho^2\) and integrating over \((0,\infty)\),
we deduce from \(|\partial_\rho\psi|\leq|\bm u|\) and
\eqref{eq:global} that
\begin{equation}\label{eq:mode-integrability}
 \int_0^\infty|a_j'(\rho)|^6\rho^2\,\mathrm{d}\rho
 \leq C\int_{D_\alpha}|\partial_\rho\psi|^6\dx
 \leq C\|\bm u\|_{L^6(D_\alpha)}^6<\infty.
\end{equation}
On the other hand, it follows from \eqref{eq:radial-mode} that
\[
 \rho^{s_j+2}a_j'(\rho)
 =s_jc_j\rho^{2s_j+1}-(s_j+1)d_j
 \longrightarrow -(s_j+1)d_j\qquad\text{as }\rho\to0.
\]
If \(d_j\neq0\), then for sufficiently small \(\delta>0\),
\[
 \int_0^\delta|a_j'(\rho)|^6\rho^2\,\mathrm{d}\rho
 \geq C\int_0^\delta\rho^{-6s_j-10}\,\mathrm{d}\rho=\infty,
\]
contrary to \eqref{eq:mode-integrability}.
Hence \(d_j=0\) and \(a_j(\rho)=c_j\rho^{s_j}\) for all \(j\geq0\).
If \(c_j\neq0\) for some \(j\geq1\), then \(s_j>0\) and
\[
 \int_0^\infty|a_j'(\rho)|^6\rho^2\,\mathrm{d}\rho
 =|s_jc_j|^6\bigg(
 \underbrace{\int_0^1\rho^{6s_j-4}\,\mathrm{d}\rho}
             _{=\,\infty\ \text{if }s_j\leq1/2}
 +\underbrace{\int_1^\infty\rho^{6s_j-4}\,\mathrm{d}\rho}
             _{=\,\infty\ \text{if }s_j\geq1/2}
 \bigg)=\infty,
\]
which again contradicts \eqref{eq:mode-integrability}. Thus, in view of \(s_0=0\),
\[
 a_0(\rho)\equiv c_0,\qquad a_j(\rho)\equiv0\quad\text{for all }j\geq1.
\]
It follows that \(\psi(\rho,\phi)=c_0Y_0(\phi)\) is constant.
Hence \(\bm u=\nabla_x\psi\equiv0\) in \(D_\alpha\),
which proves Proposition~\ref{prop:noswirl}.
\end{proof}

\begin{proof}[Proof of Theorem~\ref{thm:main}]
Since \(u_\theta\equiv0\) by Section~\ref{sec:swirl},
Proposition~\ref{prop:noswirl} yields \(\bm u\equiv0\) in \(D_\alpha\).
\end{proof}

\section*{Declaration of AI use}
During the preparation of this work, the author used AI
to revise and polish the English. The tool also assisted in checking
the proofs for possible gaps in the arguments and errors in the
calculations. The proof strategies and mathematical arguments are
the author's own. The author reviewed and edited the relevant output
and takes full responsibility for the final verification of the results
and the content of the manuscript.

\end{document}